\documentclass[a4paper,12pt]{article}
\usepackage[margin=2.5cm]{geometry}
\usepackage{indentfirst}

\usepackage{amsmath,amssymb,amsthm}
\usepackage{booktabs,graphicx,caption,enumerate,needspace}
\usepackage[numbers,sort&compress]{natbib}
\numberwithin{equation}{section}
\usepackage[colorlinks=true,allcolors=blue]{hyperref}
\hypersetup{pdfauthor={Xinyu Dai},pdftitle={A linear lower bound on the number of removable edges in bricks}}
\theoremstyle{definition}
\newtheorem{The}{Theorem}
\newtheoremstyle{citedlemma}{}{}{\normalfont}{}{\bfseries}{.}
  {5pt plus1pt minus1pt}
  {\thmname{#1}\thmnumber{ #2}\thmnote{ {\normalfont#3}}}
\theoremstyle{citedlemma}
\newtheorem{Lem}[The]{Lemma}
\theoremstyle{definition}
\newcommand{\exc}{\mathcal{E}}
\newcommand{\eps}{\varepsilon}
\newcommand{\op}{\partial}
\begin{document}
\begingroup
\renewcommand{\thefootnote}{\fnsymbol{footnote}}
\begin{center}
{\LARGE\bfseries A linear lower bound on the number of\\[4pt]
removable edges in bricks\par}
\medskip
{\large Xinyu Dai\footnote{E-mail: \href{mailto:daixinyu03520@163.com}{daixinyu03520@163.com}.}\par}
\smallskip
{\small School of Mathematics and Statistics, Minnan Normal University,
Zhangzhou, 363000, China\par}
\end{center}
\endgroup
\setcounter{footnote}{0}
\begin{abstract}
An edge of a matching covered graph is removable if its deletion leaves
a matching covered graph. Lucchesi and Murty conjectured that there is
a constant $c>0$ such that every brick of sufficiently large order $n$
has at least $cn$ removable edges. We prove their conjecture by showing
that every brick of order $n\ge8$ has at least $n/48$ removable edges.
\end{abstract}


\section{Introduction}

Graphs are finite and loopless and may have parallel edges.
We follow Bondy and Murty~\cite{BM} for general terminology and
Lucchesi and Murty~\cite{LM} for matching theory. The degree $d_G(v)$
counts multiplicities. An edge is \emph{single} if it has no parallel copy.
Let $\operatorname{sim}(G)$ denote the \emph{underlying simple graph}
of $G$ obtained by retaining just one edge from each set of parallel edges.
A \emph{perfect matching} is a set of edges meeting each vertex
exactly once. A connected graph with at least one edge is \emph{matching covered}
if each edge belongs to a perfect matching. An edge $e$ of a matching
covered graph $G$ is \emph{removable} if $G-e$ is matching covered.
Let $R(G)$ be the set of removable edges of $G$ and let $\rho(G)$ and
$\eta(G)$ denote the numbers of removable and nonremovable edges
of $G$, respectively.

A graph $G$ of order at least four is \emph{bicritical} if $G-u-v$ has
a perfect matching for any two distinct vertices $u$ and $v$ of $G$.
A \emph{brick} is a 3-connected bicritical graph. Each edge $uv$ of
a brick $G$ extends to a perfect matching by bicriticality, so $G$ is
matching covered. For each even integer $n\ge4$, let
$f(n)=\min\{\rho(G): G\text{ is a brick of order }n\}$.
If $G$ is a brick, so is $\operatorname{sim}(G)$. Since parallel edges
are removable and single edges retain their removability,
$\rho(\operatorname{sim}(G))\le\rho(G)$.

Neither $K_4$ nor the triangular prism $\overline{C_6}$ has a removable
edge. By the removable edge theorem of Lov\'asz~\cite{Lov}, every other
brick has a removable edge. Carvalho, Lucchesi and Murty~\cite{CLM99}
proved that every simple brick $G$ other than $K_4$ and $\overline{C_6}$
has at least $\Delta(G)-2$ removable edges, where $\Delta(G)$ denotes
the maximum degree of $G$. For cubic bricks this gives only one edge.
Lucchesi and Murty~\cite{LM}
conjectured that there are a real number $c>0$ and an integer $N$ such
that $f(n)\ge cn$ for every even $n\ge N$.

Linear bounds are known for several classes of bricks. Wang, Deng and
Lu~\cite{WDL} obtained the sharp lower bound $(n+2)/4$ for Halin graphs
of even order $n\ge10$. Wu, Lu and Zhang~\cite{WLZ} proved that every
simple claw-free brick of order $n\ge8$ has at least $5n/8$ removable
edges. A brick is \emph{near-bipartite} if the deletion of two edges
leaves a bipartite matching covered graph. Zhang, Lu, Wang and
Yuan~\cite{ZLWY} obtained the lower bound $(n-6)/2$ for near-bipartite
bricks of order $n\ge6$.

Lu and Qian~\cite{LQ} proved that every cubic brick of order $n\ge8$
has a matching of size at least $n/8$ consisting of removable edges.
A general brick need not have two independent removable edges.
In a wheel $W_k$ with odd rim length $k\ge5$, the removable edges
are precisely its spokes~\cite{LM}. We prove the conjecture of Lucchesi and Murty.
\begin{The}\label{main}
For every even integer $n\ge8$, $f(n)\ge n/48$.
\end{The}

\section{Preliminaries}\label{expand}

For $\emptyset\ne S\subsetneq V(G)$ write $\overline S=V(G)\setminus S$.
The \emph{cut} $\op_G(S)$ consists of the edges joining its \emph{shores}
$S$ and $\overline S$. It is \emph{nontrivial} if each shore has at
least two vertices. The two \emph{contractions} of this cut are $G/S$
and $G/\overline S$, where loops are deleted and parallel edges retained.
A cut of a matching covered graph is \emph{separating} if both contractions
are matching covered and \emph{tight} if every perfect matching meets it
exactly once. A brick with no nontrivial separating cut is \emph{solid}.

\begin{Lem}[{\cite{ELP}}]\label{elp}
A matching covered graph is a brick if and only if it is nonbipartite
and has no nontrivial tight cut.
\end{Lem}

For any nontrivial cut of a brick with odd shores, some perfect
matching meets the cut at least three times by Lemma~\ref{elp} and parity.

Let $v,z$ be vertices of equal degree in disjoint matching covered
graphs $G,H$, respectively. Fix a bijection between the edges at $v$
and those at $z$. The \emph{splicing} $G'$ of $G$ and $H$ is obtained
by deleting $v,z$ and joining the remaining ends of each pair of
corresponding edges. These edges form the \emph{splicing cut} with
contractions $G,H$.
\begin{Lem}[{\cite{LM}}]\label{splice}
A splicing of matching covered graphs is matching covered. An edge
is removable in the splicing if it is removable in each contraction
of the splicing cut in which it occurs.
\end{Lem}

We call this operation an \emph{expansion} at $v$. Each cut edge
retains the name of the corresponding edge at $v$. Only the edges of
$H-z$ are new. Partition the old edges at $v$ into \emph{groups} according to their
ends in $H-z$. If $G'$ is a brick, $|V(G)|\ge4$ and $|V(H-z)|\ge3$,
at least three groups are nonempty by 3-connectivity. A removable old
edge stays removable off the cut or in a nonsingleton group, where
it has a parallel copy in $H$. By Lemma~\ref{splice},
\begin{equation}\label{eta}
                    \eta(G')\le\eta(G)+\eta(H).
\end{equation}

Two nonremovable edges form a \emph{removable doubleton} if deleting
both leaves a matching covered graph.
\begin{Lem}[{\cite{HLX}}]\label{pair}
Let $C$ be a separating but not tight cut of a matching covered graph $G$.
Suppose one contraction is a brick with a removable doubleton $\{e,f\}$
meeting $C$ in $e$. If $e$ is removable in the other contraction,
then $f$ is removable in $G$.
\end{Lem}

If $\operatorname{sim}(H-z)$ is a triangle and $\{e\}$ is a singleton group,
write $e^*$ for the side opposite the end of $e$ when that side is single.
\begin{Lem}\label{opposite}
Suppose $G'$ is a brick, $|V(G)|\ge4$ and $\operatorname{sim}(H-z)$ is a triangle.
If $\{e\}$ is a singleton group with a single opposite side $e^*$,
then $e\notin R(G')$. If also $e\in R(G)$, then $e^*\in R(G')$.
\end{Lem}
\begin{proof}
Every perfect matching of $G'$ containing $e^*$ contains $e$.
In $H$, which is $K_4$ up to parallel edges, $e,e^*$ occur together
in perfect matchings. Deleting both leaves a $4$-cycle up to parallel
edges. Apply Lemma~\ref{pair} to this doubleton, since the splicing
cut is separating and is not tight by Lemma~\ref{elp}.
\end{proof}

A \emph{triangle insertion} $G(v;\alpha,\beta)$ selects two edges
$\alpha,\beta$ at $v$ and replaces $v$ by a simple triangle. It attaches
$\alpha,\beta$ to distinct vertices and the remaining edges to the third.
\begin{Lem}[{\cite{LM}}]\label{insert}
Let $C$ be a separating cut of a matching covered graph $G$.
If both contractions are bricks and no two vertices meet all the
edges of $C$, then $G$ is a brick.
\end{Lem}

Thus $G(v;\alpha,\beta)$ is a brick if $G$ is a brick and
$\alpha,\beta$ have distinct other ends. Indeed, the other contraction
is $K_4$ up to parallel edges and a third neighbor of $v$ gives
three independent cut edges.

\section{Expansions of bricks}\label{sequence-sec}

\begin{Lem}[{\cite{CLM12}}]\label{solid}
Let $G$ be a solid brick of order at least six. Each vertex of $G$
is incident with at most two nonremovable edges. If $uv_1,uv_2$ are
distinct nonremovable edges, then $u$ has just one other neighbor $v_3$.
For each $e\in\{uv_1,uv_2\}$ there is a partition $(I,B)$ of $V(G)$
with $|I|=|B|$ such that $e$ is the only edge within $I$, all edges
within $B$ meet $v_3$, and the edges between the parts form a spanning
matching covered graph.
\end{Lem}

\begin{Lem}[{\cite{HLX}}]\label{sequence}
Let $G$ be a nonsolid brick. There exist disjoint odd sets
$U,V\subseteq V(G)$, each of size at least three, such that
$G'=G/\overline U$ is a brick, $G''=G/\overline V$ is a solid brick
and $H=G/U/V$ is a bipartite matching covered graph in which the two
contraction vertices lie in different parts.
\end{Lem}

Fix a brick $G$ of order $n\ge8$. Since $|V(G')|<|V(G)|$ in
Lemma~\ref{sequence}, repeated application gives, in reverse order,
bricks $G_0,\ldots,G_s=G$ with $G_0$ solid. At step $i$ use the lemma
for $G_i$ with $G'=G_{i-1}$. Let $x,y$ represent $U,V$ in $H$ and
$w$ represent $\overline V$ in $G''$. Splice $G_{i-1}$ at its contraction
vertex with $H$ at $x$, then splice at $y$ with $G''$ at $w$. This
expansion recovers $G_i$, including each copy of $xy$.

Let $|V(H)|=2h+2$ and $|V(G'')|=t+1$. Omit the first splicing
if $h=0$. Step $i$ replaces one vertex by $a_i=2h+t$ vertices. Give all
new vertices and edges distinct names. Step $i$ is a triangle insertion
precisely when the $a_i$ new vertices induce a simple triangle and at
least two groups are singletons.

A vertex is \emph{cubic} if its degree is three and \emph{high} if its
degree is at least four. A triangle insertion is of \emph{type~I} at
a cubic vertex and of \emph{type~II} at a high vertex. All other steps
are \emph{exceptional}. Let $C,T$ count insertions of types I, II,
respectively, and let $\exc$ be the set of indices of exceptional steps.
With $n_0=|V(G_0)|$ and $r=\rho(G)$ we have
\begin{equation}\label{order}
            n=n_0+2(C+T)+\sum_{i\in\exc}(a_i-1).
\end{equation}

\subsection{The number of nonremovable edges}\label{count}

\begin{Lem}[{\cite{LM}}]\label{strict}
Let $H$ be a bipartite graph with parts $A,B$ of equal size at least
two. Then $H$ is matching covered if and only if every
$\emptyset\ne S\subsetneq A$ has at least $|S|+1$ distinct neighbors.
\end{Lem}

\begin{Lem}[{\cite{CLM12}}]\label{unique}
Let $H$ be a bipartite matching covered graph with parts $A,B$ of size
at least two. For each nonremovable edge $e$ there exist
$\emptyset\ne S\subsetneq A$ and $\emptyset\ne T\subsetneq B$ with
$|S|=|T|$ such that $e$ is the only edge from $S$ to $B-T$.
\end{Lem}

Lu and Xue~\cite{LX} proved that every edge at $x$ or $y$ is removable
in the graph $H$ of Lemma~\ref{sequence}.
\begin{Lem}\label{hall}
Suppose $h>0$. Then $H-x-y$ has a perfect matching, and every such
matching contains all the nonremovable edges of $H$. Consequently,
these edges form a matching of size at most $h$.
\end{Lem}
\begin{proof}
Let $A,B$ be the parts of $H$ with $x\in A$ and $y\in B$.
As $|A|=|B|=h+1\ge2$, adding an edge $xy$ preserves the condition
in Lemma~\ref{strict}. A perfect matching through it gives one of $H-x-y$.

For a nonremovable edge $e$ take $S,T$ as in Lemma~\ref{unique}.
Suppose $y\notin T$. In $G_i$ delete a vertex of $T$ and the end of $e$
on the $B-T$ side, using its actual end in $V$ if $e$ meets $y$ in $H$.
Each vertex of $S-\{x\}$ now needs a mate in $T$. If $x\in S$, all
surviving edges leaving $U$ go to $T$, and $U$ is odd, so it needs
a further mate there. This requires $|S|=|T|$ mates with only $|T|-1$
available, contrary to bicriticality. Hence $y\in T$. Interchanging
the parts and using $B-T,A-S$ gives $x\notin S$. In $H-x-y$ only
$|S|-1$ vertices of $T$ remain, forcing $e$.
\end{proof}

\begin{Lem}[{\cite{CLM06}}]\label{wheel}
The only simple solid brick of order six is $W_5$.
\end{Lem}

\begin{Lem}[{\cite{LM}}]\label{spokes}
For odd $k\ge5$, the removable edges of $W_k$ are precisely its spokes.
\end{Lem}

For a matching covered graph $G$, let
\[
 \eps(G)=\sum_{v\in V(G)}(d_G(v)-3),\qquad
 F(G)=2\rho(G)-\eps(G)=3|V(G)|-2\eta(G).
\]
Let $g_0=F(G_0)/2$ and $g_i=(F(G_i)-F(G_{i-1}))/2$ for $1\le i\le s$.
Let $b_i=0$ if $t=3$ and $b_i=3(t-1)/2-\eta(G'')$ otherwise.
\begin{Lem}\label{gain}
We have $g_0\ge0$, and $g_0\ge n_0/2$ if $n_0\ge6$. At each
step $i$, $g_i\ge2h+b_i$. If $t\ge5$, then $b_i\ge\max\{1,(t-5)/2\}$.
\end{Lem}
\begin{proof}
By Lemma~\ref{solid}, $\eta(G_0)\le n_0$ if $n_0\ge6$. For $n_0=4$
we have $\eta(G_0)\le6$, since parallel edges are removable.
By~\eqref{eta} and Lemma~\ref{hall}, the first splicing increases
$F$ by at least $6h-2\eta(H)\ge4h$ when $h>0$. For $t\ge5$ the
second increases $F$ by at least $2b_i\ge t-5$ by Lemma~\ref{solid}.
If $t=5$, $\operatorname{sim}(G'')$ is solid since adding parallel
copies preserves separating cuts. Thus $\operatorname{sim}(G'')=W_5$
and $\eta(G'')\le5$ by Lemmas~\ref{wheel} and~\ref{spokes}, so $b_i\ge1$.

For $t=3$ map each singleton of the second splicing to a fixed
copy of its opposite side and every other old edge to itself.
This injection preserves removability by Lemmas~\ref{splice}
and~\ref{opposite}. If there are $\mu$ extra copies on the sides,
at least $\mu$ removable edges on multiple sides have no preimage.
As $3+\mu$ edges are added, $\eta$ increases by at most three.
Thus $F$ does not decrease.
\end{proof}

Let $\nu_i$ count the high vertices of $G_i$. By Lemma~\ref{gain} and telescoping,
\begin{equation}\label{totalgain}
 \sum_{i=0}^s g_i=r-\eps(G)/2,\qquad \nu_s\le\eps(G)\le2r.
\end{equation}
Let $\theta_i=g_i-2h-b_i$ for $1\le i\le s$ and $\Theta=\sum_{i=1}^s\theta_i$.

\subsection{Images of edges}\label{images}

For $t=3$, use the injection in the proof of Lemma~\ref{gain}
at the second splicing, even if $h>0$. At every other splicing, an old edge maps to
itself unless it is a cut edge nonremovable in the attached graph,
in which case it has no image. Composition gives a partial injection
from $E(G_{i-1})$ to $E(G_i)$ preserving removability. Edges in a
nonsingleton group of the full expansion map to themselves, having
parallel copies at $x$ or at $w$.

An \emph{occurrence} is an edge at a specified stage, including the
intermediate stage if $h>0$. An \emph{edge path} is a maximal sequence
of occurrences linked by the injections. It starts at an occurrence
with no preimage. Distinct paths share no occurrence.
\begin{Lem}\label{dis}
Consider edge paths starting on an old edge just after a splicing
or on a new single side at the second splicing when $t=3$.
At most $\Theta$ of these paths contain a removable edge or end before $G_s$.
\end{Lem}
\begin{proof}
Count a path at its first removable occurrence. If it has none,
count it at its last occurrence only if it ends early. For the first
splicing and for the second when $t\ge5$, use the notation of
Section~\ref{expand} and consider $\eta(G)+\eta(H)-\eta(G')$.
Each nonremovable old edge with a removable image contributes one.
A cut edge without an image contributes
one if nonremovable in $G$ and one if removable in $G'$, since it is
counted in $\eta(H)$. This covers both an end and a new start on the
same edge. Other contributions are nonnegative by Lemma~\ref{splice}.
By Lemma~\ref{hall}, at the first splicing this difference is at most the
increase in $F/2$ minus $2h$. At the second, for $t\ge5$, it
equals the increase in $F/2$ minus $b_i$.

When $t=3$, no path ends at the second splicing. With $\mu$ extra
copies on the sides, the increase in $\rho$ equals that in $F/2$ plus
$\mu$. Omitting $\mu$ removable parallel copies without preimages
still counts every first removable occurrence in question. Summing
gives the bound.
\end{proof}

\section{Triangle insertions}\label{two}

\begin{figure}[htbp]
\centering
\includegraphics[width=.98\linewidth]{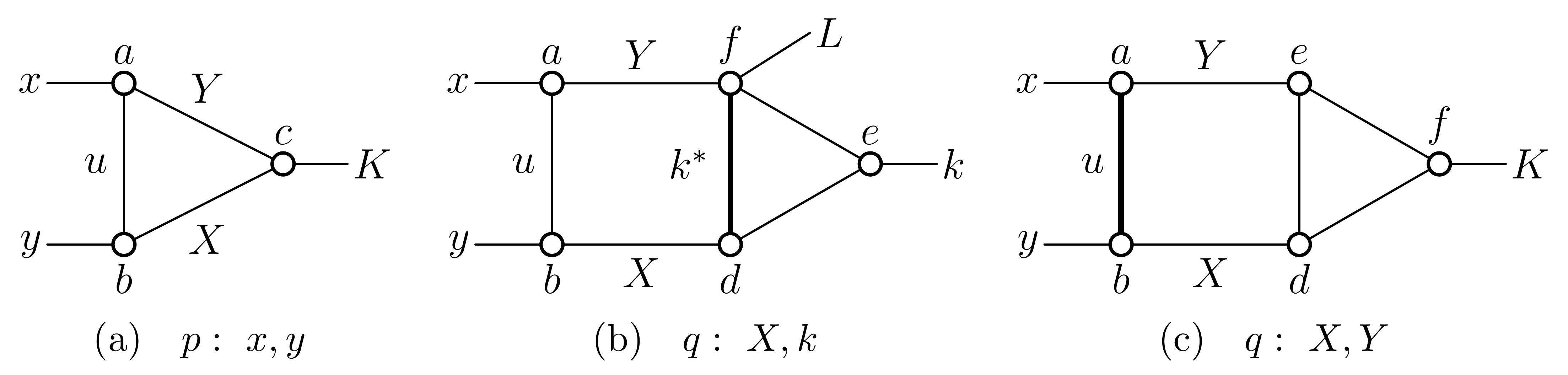}
\caption{The insertion $p$ and two choices for $q$. In (b), $k\in K$
and $L=K\setminus\{k\}\ne\emptyset$. A line labeled $K$ or $L$
represents the entire group. The thick edges are removable in $G''$.}
\label{fig:two}
\end{figure}

A triangle insertion adds two vertices but need not increase $F$.
For instance, inserting a triangle at a vertex of $K_4$ gives the prism.
In Fig.~\ref{fig:two}, $p$ and $q$ denote two successive insertions.

\begin{Lem}\label{local}
Let $G'$ be a brick obtained from a brick $G$ by replacing $v$ with
a simple triangle $abc$. Let $K$ be the group at $c$, and let $G''$
be obtained from $G'$ by a triangle insertion at $c$.
\begin{enumerate}[(i)]
\item If the groups at $a,b$ are $\{x\},\{y\}$, respectively, $|K|\ge2$
and the insertion selects $bc$ and $k\in K$, then $k^*\in R(G'')$.
Moreover, $y\in R(G)$ implies $y\in R(G'')$.
\item If the insertion selects $bc$ and $ac$, then $ab\in R(G'')$.
\end{enumerate}
\end{Lem}
\begin{proof}
Let $X=bc$, $Y=ac$ and $u=ab$. In both cases the selected edges
have distinct other ends, so $G''$ is a brick by Lemma~\ref{insert}.
In (i) let $L=K\setminus\{k\}$ and let $d,e,f$ receive $X,k,L\cup\{Y\}$,
respectively. Thus $k^*=df$. Table~\ref{tab:local} gives extensions
of perfect matchings of $G$ to $G''$.
\begin{table}[htbp]
\centering
\caption{Extensions of a perfect matching of $G$ in Fig.~\ref{fig:two}(b).}
\label{tab:local}
\begin{tabular}{@{}lcccc@{}}
\toprule
Edge at $v$ & $x$ & $y$ & $k$ & $\ell\in L$\\
\midrule
Edges to add & $bd,ef$ & $af,de$ & $bd,af$ or $ab,df$ & $ab,de$\\
\bottomrule
\end{tabular}
\end{table}

Use only the first choice for $k$. Since $G$ is matching covered
and $L\ne\emptyset$, the extensions cover every edge except $df$.
If $y\in R(G)$, extend the perfect matchings of $G-y$ using
both choices for $k$. These extensions cover $G''-y$.

(ii) Let $d,e,f$ receive $X,Y,K$, respectively. For perfect matchings of $G$ entering
at $a,b,c$ add $bd,ef$, $ae,df$ or $bd,ae$, respectively. These
extensions cover all edges except $ab,de$. By Lemma~\ref{elp} and
parity some perfect matching of $G'$ uses all three groups. Adding
$de$ covers the missing edge while avoiding $ab$.
\end{proof}

Lu and Qian~\cite{LQ} interchanged splicings at distinct vertices.
Here the common end of the selected edges may itself be expanded.
\begin{Lem}\label{commute}
Let $0\le p<q\le s$. Suppose that $\alpha,\beta$ have a common end
$v_i$ and distinct other ends in $G_i$ for $p\le i<q$.
Let $\widehat G_i=G_i(v_i;\alpha,\beta)$. Then
$\widehat G_p,\ldots,\widehat G_{q-1}$ form a sequence of bricks,
each after the first obtained from its predecessor by one expansion.
\begin{enumerate}[(i)]
\item Each side opposite $\alpha$ or $\beta$ that is removable in
$\widehat G_p$ remains removable in $\widehat G_{q-1}$.
\item Let $\gamma\in E(G_p)$ be an edge not incident with $v_p$ and
removable in $\widehat G_p$. If its image in $G_{q-1}$ is defined,
then this image is removable in $\widehat G_{q-1}$.
\end{enumerate}
\end{Lem}
\begin{proof}
Each $\widehat G_i$ is a brick by Lemma~\ref{insert}. Write $def_i$
for the inserted triangle, with $\alpha,\beta$ at $d,e$, respectively.
An expansion away from $v_{i-1}$ gives $\widehat G_i$ with $f_i=f_{i-1}$
since the ends of a common edge are assigned independently. Both
opposite sides are off its cut.

For an expansion at $v_{i-1}$, expand $f_{i-1}$ instead. It has the
same degree. Replace $\alpha,\beta$ in the splicing bijection by
$df_{i-1},ef_{i-1}$, respectively. Both go to the same vertex $f_i$,
since $\alpha,\beta$ stay together. This gives $\widehat G_i$ with
$\alpha,\beta$ still at $d,e$. The opposite sides lie in a nonsingleton
group, proving (i) by Lemma~\ref{splice}.

Whenever defined, the image of $\gamma$ in $G_i$ avoids $v_i$ by induction. An expansion
of the common end fixes the preceding image, and any other expansion
either keeps it or maps it to a new internal edge. Thus the modified
sequence gives the same images, with the same choices of copies.
Each defined image preserves removability, proving (ii).
\end{proof}

If $q$ selects $\alpha,\beta$, then $\widehat G_{q-1}=G_q$.
Give priority to any prescribed type~I insertion whose vertex is
already present. Its three neighbors remain distinct, so
Lemma~\ref{commute} moves it forward without changing the attached
graphs or step types. After a type~II insertion, perform the prescribed
type~I insertions at $a,b$ before their descendants. Fix this order
before computing the $g_i$ and tracing the edge paths.

\begin{Lem}\label{group}
Suppose that splicing a matching covered graph $G$ with a brick $H$
at $w\in V(H)$ yields a brick $G'$. Let $K$ be the group at $c\in V(H-w)$,
where $|K|\ge2$. If a triangle insertion at $c$ selects $k\in K$
and $cb\in E(H-w)$, then $k^*$ is removable in the resulting graph.
\end{Lem}
\begin{proof}
Let $d,e,f$ receive $cb,k$ and the remaining edges, respectively.
By Lemma~\ref{insert} the insertion gives a brick. Join perfect
matchings of the contractions along a cut edge other than $k$ and
extend across the triangle. This covers all cut edges except $k$ and
all internal edges of $H-w$, since $k$ has a parallel copy in $H$.
Using $cb$ or a member of $K-\{k\}$ covers $ef$ or $de$.

For each perfect matching of $G$ using $k$, retain it and add
a perfect matching of $H-w-b$ by bicriticality, sending its edge
at $c$ to $f$. Add $db$. This covers $k$ and all remaining old edges.
All these matchings avoid $df$.
\end{proof}

\section{Two forests}

\subsection{Insertions at high vertices}

At a type~II step $p$ use the notation of Fig.~\ref{fig:two}(a).
The selected edges $x,y$ go to $a,b$ and the remaining set $K$ to
$c=c_p$, where $|K|\ge2$. Let $X=bc$, $Y=ac$ and
$z(p)=|\{X,Y\}\cap R(G_p)|$.

Although $x$ maps to $X$, the edge $x$ can still be selected at
its other end. We therefore follow each incidence of an edge at a
high vertex separately. Call such a sequence of incidences a
\emph{segment}. Start one at each high end of each edge of $G_0$.
Expanding the other end has no effect. At step $p$ the segments
on $x,y$ at the expanded vertex terminate. Those on $K$ continue
at $c$, where two new segments start on $X,Y$. At an exceptional
step continue only the segments in nonsingleton groups with a high
new end. Start one at each remaining incidence at a new high vertex.

Suppose the two segments selected at a type~II step $q$ start at
different times and the later one starts on $X$ at $p$. Make $q$ a
child of $p$ if $Y\notin R(G_p)$. Apply the symmetric rule for $Y$.
All other type~II steps are roots. Since the parent is unique when
it exists and $p<q$, this defines a forest $\mathcal F_2$.
\begin{Lem}\label{five}
Each tree of $\mathcal F_2$ has at most five vertices, at most two
of which have $z=1$.
\end{Lem}
\begin{proof}
Let $q$ be a child of $p$ through $X$. Expansions never identify
vertices, so the selected segments share an end from $p$ onwards.
Thus $q$ selects $X$ and some $k\in K$. Their other ends are distinct
in $G_p$. By Lemmas~\ref{local}(i) and~\ref{commute}(i), $k^*$ is
removable in $G_q$. If $X\in R(G_p)$, insert at $c$ immediately.
By Lemmas~\ref{opposite} and~\ref{commute}(i) its opposite is removable
in $G_q$, even if $X$ loses removability before $q$.
Since $Y\notin R(G_p)$, we have $z(q)\ge z(p)+1$.
Each nonremovable member of $\{X,Y\}$ permits at most one child
through the other segment. Thus $p$ has at most $2-z(p)$ children.
The root has at most two children, each with at most one child.
All grandchildren are leaves with $z=2$, proving the assertion.
\end{proof}

Count $2$ per type~II step and another $2$ when $z(p)=1$ for a possible
type~I insertion at $a$ or $b$. By Lemma~\ref{five} a tree contributes
at most $2\cdot5+2\cdot2=14$. Let $\omega(p)=14,6,2$ for $z(p)=0,1,2$,
respectively. Since $14=2+2\cdot6$ and $6=4+2$, $\omega(p)$ bounds
the contribution of the subtree rooted at $p$. At each leaf we may
subtract $12,2,0$, respectively, from the root bound.

\subsection{Insertions at cubic vertices}

In the forest $\mathcal F_1$ of type~I steps, the children of a step
are the type~I steps expanding its new vertices. Choose each child
whose siblings are all leaves. Starting with the side opposite its
vertex in the parent triangle, follow its images until just before
an exceptional expansion of either end or until $G_s$.

Let $\mathcal B$ consist of the final occurrences of the edges in $R(G)$
and, just before each exceptional expansion of a cubic vertex, the
occurrences of all removable edges at that vertex. An edge at two
different stages gives two occurrences.
\begin{Lem}\label{cubic}
Let $\mathcal T$ be a nontrivial tree of $\mathcal F_1$ with
$s(\mathcal T)$ chosen children. Then $|V(\mathcal T)|\le4s(\mathcal T)-2$.
The terminal occurrences for the chosen children over all trees
are distinct members of $\mathcal B$.
\end{Lem}
\begin{proof}
Let $m_j$ count the internal vertices with $j$ internal children
and let $\ell$ count all children of the $m_0$ vertices.
The internal vertices induce a tree, so $\ell\ge m_0=1+m_2+2m_3$.
Thus $s(\mathcal T)=\ell+m_1$ and
\[
 |V(\mathcal T)|\le1+\ell+3(m_1+m_2+m_3)\le4s(\mathcal T)-2.
\]

Both ends of each traced side stay cubic. By priority no exceptional
step intervenes between parent and child. At a cubic vertex any two
incident edges may be regarded as selected. Taking the two sides at
the child gives a removable image by Lemmas~\ref{local}(ii)
and~\ref{commute}(ii), even if a sibling goes first. The first insertion
at either end, if any, is a sibling and hence a leaf. The image then
lies in its triangle, where no further type~I insertion occurs.
Thus no traced portion contains another chosen side. By injectivity,
the terminal occurrences in $\mathcal B$ are distinct.
\end{proof}

A \emph{wheel step} has $h=0$ and $G''=W_5$ with hub $w$.
For a high vertex $v$, let $\tau(v)=12$ if $v$ survives in $G$, $10$
if it undergoes a wheel step, and $0$ otherwise. Let $Z$ count the cubic
vertices of $G_0$ and those introduced at exceptional steps. Let
$g_{\rm I}$ be the sum of $g_i$ over type~I steps and $\mathcal I_2$
the set of indices of type~II steps.
\begin{Lem}\label{sum}
Let $\mathcal R$ be the set of roots of $\mathcal F_2$. Then
\[
 2(C+T)+\sum_{p\in\mathcal I_2}\tau(c_p)
 \le 2Z+10|\mathcal B|+6g_{\rm I}+\sum_{q\in\mathcal R}\omega(q).
\]
\end{Lem}
\begin{proof}
By Lemma~\ref{cubic}, $2|V(\mathcal T)|\le2+8s(\mathcal T)-6$ for
each nontrivial tree. Counting $2$ per root and $8$ per chosen
occurrence thus leaves $6$ per nontrivial tree and at least $2$
of the $10$ per occurrence in $\mathcal B$. The term $2Z$ accounts
for all roots of $\mathcal F_1$ except those at $a,b$ of type~II steps.

Fix a type~II step $p$ with $X=bc\in R(G_p)$. If $b$ undergoes a
type~I insertion, associate the side opposite $X$ with the root at $b$.
If $c$ undergoes a wheel step while $b$ is still present, take the spoke
$X$ and associate it with the root at its rim end, if any.
By priority $b$ then has no type~I insertion. The edges so obtained
are removable by Lemma~\ref{opposite} in the first case and
Lemmas~\ref{splice} and~\ref{spokes} in the second.

Trace these edges to $\mathcal B$ as before. Tracing back while both
ends are cubic recovers the start, whose predecessor has a high end.
Thus their terminal occurrences are distinct. The associated roots
are distinct too, since the spokes have distinct rim ends.
Only the associated tree can supply a chosen side on this portion.
Indeed, both ends start in the triangle at $b$ in the first case,
and only the rim end can undergo a type~I insertion in the second.
For a nontrivial tree its $6$ and the unused $2$ give $8$.
Otherwise all $10$ remain. After counting $2$ for the root at $b$,
at least $6$ remain in the first case and $8$ in the second, as
$2Z$ already includes any rim root. Treat $Y$ similarly.

For $z(p)=2$ this accounts for both possible roots. For $z(p)=1$
the extra $2$ in the weight of $p$ accounts for the other root.
For $z(p)=0$ the image of $X$ is removable after the insertion at $a$
by Lemma~\ref{local}(ii) and, if $b$ goes first, Lemma~\ref{commute}(ii).
Likewise for $Y$ at $b$. By priority the first changes occur at $a$
or $b$. The images are distinct by injectivity and different $p$
use different insertions. Each change contributes one to $g_{\rm I}$,
so $2g_{\rm I}$ suffices.

It remains to bound $\tau(c)$. If $\tau(c)>0$, neither new segment
at $c$ is selected, so $p$ is a leaf. Each removable side gives
$6$ or $8$ as above, or $10$ if its cubic end undergoes an exceptional
step first or both ends survive. In the latter cases the high end
$c$ of the occurrence in $\mathcal B$ determines $p$.
For $z(p)=0$ the leaf alone gives $12$, and for $z(p)=2$ the two
sides give at least $12$. For $z(p)=1$ the leaf gives $2$, enough
with $10$ or with $8$ at a wheel step. If only $6$ is available, say
from $X$ at $b$, the image of $Y$ becomes removable as above.
The remaining $4g_{\rm I}$ therefore suffices, since different $p$
use disjoint insertions.
\end{proof}

\section{Proof of Theorem~\ref{main}}\label{initial}

We first consider the separation of parallel edges.
\begin{Lem}\label{cutgain}
At step $i$, among the edges of $\op_{G_i}(V)$ incident with a fixed
vertex of $\overline V$, at most one is nonremovable in $G''$.
If $t\ge5$ and $\eta(G'')=t+1$, then $\theta_i\ge2$.
\end{Lem}
\begin{proof}
If two cut edges are nonremovable in $G''$, they are single.
By Lemma~\ref{solid} or $\operatorname{sim}(G'')=K_4$, $w$ has just one
further neighbor $d$. Every other cut edge meets $d$. By
Lemma~\ref{elp} and parity some perfect matching of $G_i$ uses
three cut edges, hence both nonremovable edges. This proves the first assertion.

If $t\ge5$ and $\eta(G'')=t+1$, every vertex meets two nonremovable
edges by Lemma~\ref{solid}, so $\operatorname{sim}(G'')$ is cubic.
Let $e_1,e_2$ be these edges at $w$. For $e\in\{e_1,e_2\}$ take
$(I,B)$ from that lemma at $w$. Comparing degree sums in
$\operatorname{sim}(G'')$ gives just one edge within $B$ up to parallel
copies. It meets $d$. Since all edges from $w$ to $d$
are removable, the other two edges at $d$ are single and nonremovable.
Thus there is a unique edge $f$ within $B$. By balance $e,f$ occur
together in perfect matchings, and $G''-e-f$ is matching covered.
The two doubletons are disjoint since $e_1,e_2$ are adjacent.

The other contraction $G_i/V$ is matching covered by Lemma~\ref{splice}
if $h>0$ and equals $G_{i-1}$ otherwise. If $e$ is nonremovable
there, it is counted twice in $\eta(G_i/V)+\eta(G'')$. Otherwise
$f$ is removable in $G_i$ by Lemma~\ref{pair}. Each doubleton thus
contributes at least one on $e$ or $f$. By Lemmas~\ref{splice} and~\ref{gain},
$\theta_i\ge\eta(G_i/V)+\eta(G'')-\eta(G_i)\ge2$.
\end{proof}

If the segments selected by $q\in\mathcal R$ start at steps $i,j$,
assign $q$ to $p=\max\{i,j\}$, counting $G_0$ as step zero. The segments
share an end from $p$ until $q$. Let $\mathcal A$ consist of the roots
$q$ with $p>0$ satisfying one of the following conditions.
\begin{enumerate}[(i)]
\item Step $p$ is a triangle insertion.
\item $p\in\exc$, $a_p=3$ and the new triangle $abc$ is simple with
two high vertices. At one of them, say $c$, $q$ selects the segments
starting on $ac$ and $bc$ at step $p$.
\item $a_p>3$. For some new edge of step $p$, $q$ selects one of
the two segments starting on that edge at $p$, and an earlier root
assigned to $p$ selects the other. Both selections give removable
sides opposite that edge.
\end{enumerate}
\begin{Lem}\label{assigned}
We have $6g_{\rm I}+\sum_{q\in\mathcal A}\omega(q)\le20\Theta$.
\end{Lem}
\begin{proof}
The three cases are disjoint. In (i) $p$ has type~II since a
type~I insertion starts no segment.
If $q$ selects $X,Y$ in (i) or the two sides at $c$ in (ii), then
$c$ receives a nonsingleton group, so $ab$ starts a path. It ends early or its
image is removable at $q$ by Lemmas~\ref{local}(ii) and~\ref{commute}(ii).
Indeed, the image, if defined, avoids the common end and is fixed at $q$.
The starting side determines $p,c$ and hence $q$.

In the remaining case of (i), $q$ selects, say, $X,k$ with
$k\in K$. Lemmas~\ref{local}(i) and~\ref{commute}(i) give a removable
$k^*$, so $\omega(q)\le6$. Since $q$ is a root, $Y\in R(G_p)$.
If $y\in R(G_{p-1})$, the path starting on $y$ just after $p$ ends
early or has a removable image at $q$ by Lemmas~\ref{local}(i)
and~\ref{commute}(ii). Otherwise $y$ maps to $Y$, contributing one to
$g_p$. These starts and changes are distinct since the segment on $X$
is selected only once, and similarly for $Y$.

In (iii) choose one edge for $q$ even if both qualify. At its first
selection it maps to its opposite. Consider the last splicing before
$q$ at which it does not map to itself. The old edge then has no
preimage, so it starts a path reaching a removable opposite at $q$.
Thus $\omega(q)\le6$. The two segments starting on this edge at $p$
determine the later root, so distinct roots give distinct starts.

A path starting on an old edge may occur in both (i) and (iii),
with total weight at most $6+6$. One starting on a new single side
occurs only once, with weight at most $14$. Lemma~\ref{dis} bounds
the total by $14\Theta$. The changes $y\mapsto Y$ or $x\mapsto X$ in (i)
give at most $6\sum_{p\in\mathcal I_2}g_p$. Adding $6g_{\rm I}$
gives at most $6\Theta$ since $\theta_i=g_i$ for triangle insertions.
\end{proof}

For $i\in\exc\cup\{0\}$ let $\mathcal R_i$ consist of the roots
outside $\mathcal A$ assigned to $i$. These sets partition
$\mathcal R-\mathcal A$ by (i). Let $s_i$ count the segments starting
at $i$ and $\sigma_i$ be the sum of $\tau(v)$ over the high vertices
introduced at $i$, including those of $G_0$ for $i=0$. Let
\[
 D_i=\max\Big\{0,\ \sigma_i+\sum_{q\in\mathcal R_i}\omega(q)-3s_i\Big\}.
\]
For $i\in\exc$ let $j_i$ count the new high vertices, $\ell_i$ the
segments ending at $i$, and $w_i$ indicate a wheel step. Let $u_i$
count the occurrences recorded in $\mathcal B$ just before step $i$.
The term $10|\mathcal B|$ in Lemma~\ref{sum} includes $10r$.
Of the desired $48r$, this leaves $38r=19\eps(G)+38\sum_{i=0}^s g_i$
by~\eqref{totalgain}. Accordingly, let
\[
 Q_i=(a_i-1)+2(a_i-j_i)+10(u_i-w_i)+3\ell_i+D_i-19(\nu_i-\nu_{i-1}).
\]
\begin{Lem}\label{remaining}
For every exceptional step $i$, $Q_i+20\theta_i\le38g_i$. If the
vertex expanded at $i$ is cubic and incident with no removable edge
of $G_{i-1}$, then $Q_i+20\theta_i\le38g_i-18$.
\end{Lem}
\begin{proof}
Of the two segments selected by $q\in\mathcal R_i$, at least one
starts at $i$. If the corresponding edges have distinct other ends
in $G_i$, each edge removable there gives a removable opposite at $q$
by Lemmas~\ref{opposite} and~\ref{commute}(i). Thus one such edge
gives $\omega(q)\le6$ and two give $\omega(q)=2$.

Parallel edges must separate at the other end before $q$, since
otherwise two vertices meet the whole splicing cut at $q$, contrary
to Lemma~\ref{elp} and parity. Both are removable up to separation.
At that step splicing with $H$ preserves both by Lemmas~\ref{splice}
and~\ref{hall}. Only a cut edge at the second splicing can lose
removability. If both cross, they share an end outside the new shore, so at
most one loses removability by Lemmas~\ref{splice} and~\ref{cutgain}.
Hence $\omega(q)\le6$, with equality possible only if one loses
removability.

Allow $3$ per segment starting at $i$. A vertex contributing to
$\sigma_i$ has no selections. At each vertex of $G''-w$ at most
two internal edges are nonremovable in $G''$ by Lemma~\ref{solid}
or $\operatorname{sim}(G'')=K_4$. At most one old edge
starts a segment there, since it requires a singleton group. Thus
at most one pair of new segments needs $14$ instead of $6$.
If older segments occur, there is no old singleton. With an older partner, an internal
edge needs at most $6$, or $2$ if removable, since the partner gives a
removable opposite by Lemmas~\ref{group} and~\ref{commute}(i). Thus
the two possibly nonremovable internal edges give an excess of at most
$2\cdot3$ separately or $8$ together. The bound $8$ also holds for
$\tau$ since there are at least two internal segments. Edges of $H$ off $x$
are considered separately below.

\smallskip\noindent\textit{Case 1.} $a_i=3$.
Then $h=b_i=0$ and $t=3$. Since $i$ is exceptional, there is a multiple
side or at least two nonsingleton groups. Thus $j_i\ge2$.
Since $D_i\le8j_i$ and at most two groups are singletons
at a high old vertex, $Q_i\le8+30-13j_i$. This suffices for $j_i=3$.
At a cubic old vertex $\ell_i=0$ and $Q_i\le8+10u_i-13j_i$, giving
the stronger bound when $u_i=0$.

Let $j_i=2$. For a simple triangle both high vertices receive
nonsingleton groups. Thus $\ell_i=1$ and $Q_i=D_i-12$. At either
vertex the two sides cannot be paired together in $\mathcal R_i$
by (ii) in the definition of $\mathcal A$. With older partners or
for $\tau$ they need at most $12$, giving $D_i\le2(12-6)=12$.

Now let $ab$ have $k\ge2$ copies and let $c$ be cubic. If the old
vertex is cubic, at least $u_i-1$ of $ac,bc$ are removable by
Lemma~\ref{opposite}. At each high vertex only the single side and
the singleton can start nonremovable. Hence
\[
 Q_i\le -34+10u_i+8(2-\max\{0,u_i-1\})\le-4.
\]
If the old vertex is high, an end receiving a nonsingleton group
has excess at most $3$, for the single side with an older partner.
This also bounds the excess for $\tau$ since $k+1\ge3$. If both
groups are nonsingletons, $Q_i=D_i-12\le-6$.

Suppose $a$ receives a nonsingleton and $b$ a singleton. Then
$\ell_i=2$ and $Q_i=D_i-9$. The single side at $a$ needs at most
$6$, and the single side and singleton at $b$ at most $14$ together,
even if each is paired with a copy. We show that the $2k$ segments
on the copies need at most $6k-2$ more. If no two copies are paired,
$14$ suffices at $b$, leaving $3k$ unused. Otherwise each pair of
copies needs at most $6$. An unpaired segment needs at most $2$
with an older partner. At an end contributing to $\sigma_i$ all $k$
segments are unused and $6+3k\ge12$. Thus $3$ per segment suffices.
If both copies of the first pair remain removable at separation,
that pair needs only $2$, saving $4$.
If one loses removability, it enters a singleton group by
Lemmas~\ref{splice} and~\ref{hall}. At the separating end the segment
that starts at $i$ thus terminates before the first pair is selected.
In this case neither end contributes to $\sigma_i$, since one has
a selection and a wheel step preserves removability. For $m$ pairs of copies,
$2k-2m$ is therefore a positive even number, so $6m+2(2k-2m)\le6k-2$. Thus
$D_i\le6+14+6k-2-3(2k+3)=9$.

\smallskip\noindent\textit{Case 2.} $a_i>3$.

\smallskip\noindent\textbf{Claim.} $D_i\le8j_i+17h$.

\smallskip
Let $A,B$ be the parts of $H$ with $x,y$ removed, respectively.
If $h=0$ both are empty and the bound for $G''-w$ suffices. Let $h>0$.
Edges of $H$ off $x$ join $A$ to $B$ or $G''-w$.
Those removable in $H$ and in $G''$ when present there form a set
$E'\subseteq R(G_i)$ by Lemma~\ref{splice}.

For each root in $\mathcal R_i$ using edges of $E'$ with two high
ends, choose one such edge giving a removable opposite. This is
possible for distinct other ends, in particular with an older partner
ending in $U$. For parallel edges both belong to $E'$ and at least
one gives a removable opposite. By (iii) in the definition of $\mathcal A$, no edge is
chosen twice in $\mathcal R_i$. Its two segments suffice for the weight of at most $6$.

For the remaining pairs using $E'$, each such edge has only one high
end. The weight is at most $6$. With an older partner the
end in $A$ is cubic, since $A$ has no older segments. At most $3h$
such edges need $3$ more each.

For other pairs and $\tau$ the excess at each high vertex of
$A\cup B$ is at most $12$. Indeed, by Lemma~\ref{hall} the nonremovable
edges of $H$ form a matching avoiding $x,y$. At a vertex of $A$ at most
one further edge is nonremovable in $G''$ by Lemma~\ref{cutgain}.
At a vertex of $B$ there may instead be an old singleton, which excludes
older partners. Thus at most one pair per vertex can require $14$.
Even with an older partner at $B$, the new segment supplies $3$
of the $14$. In $G''-w$ an edge nonremovable at $w$ is single there,
so it takes the place of the old singleton in the bound of $8$.
This proves the claim since $4|A\cup B|+9h=17h$.

By Lemma~\ref{strict} each vertex of $B$ has a neighbor other than
$x$, so at most two old segments end there. At most one ends at each
vertex of $G''-w$, which has at least two neighbors there.
Thus $\ell_i\le2h+t=a_i$. The claim gives
\[
 Q_i\le29h+6t+18-13j_i-10w_i.
\]
Since $h\ge1$ for $t=3$ and $t\le2b_i+5$ otherwise by Lemma~\ref{gain},
$Q_i\le38(2h+b_i)$ if $h\ge1$ or $b_i\ge2$. For $h=0$ and $b_i=1$,
either $t=5$ or $t=7$. If $t=5$, then $Q_i\le35$ for $j_i\ge1$.
For $j_i=0$, $\operatorname{sim}(G'')=W_5$ by Lemma~\ref{wheel}. All vertices
except $w$ are cubic, so this is a wheel step and $Q_i\le38$.
If $t=7$, then $\eta(G'')=8$ and Lemma~\ref{cutgain} gives
$Q_i\le60\le38+18\theta_i$. Finally, at a cubic old vertex with
$u_i=0$, $\ell_i=0$ and the claim gives
$Q_i\le23h+3t-1\le38(2h+b_i)-18$ by Lemma~\ref{gain}.
\end{proof}

\begin{proof}[\normalfont\bfseries Proof of Theorem~\ref{main}]
At each high vertex of $G_0$ at most three edges are nonremovable
by Lemma~\ref{solid} or $\operatorname{sim}(G_0)=K_4$. As in Lemma~\ref{remaining},
at most one pair there has weight greater than $6$. Hence $D_0\le8\nu_0$.

Each high vertex originates in $G_0$, at an exceptional step or
as some $c_p$. Summing $\tau$ and using the partition of $\mathcal R$,
Lemmas~\ref{sum} and~\ref{assigned} give
\[
 2(C+T)+12\nu_s+10\sum_{i\in\exc}w_i
 \le2Z+10|\mathcal B|+20\Theta+\sum_{i\in\exc\cup\{0\}}(3s_i+D_i).
\]
Each type~II step starts and ends two segments. Thus
$\sum_{i\in\exc\cup\{0\}}s_i=\eps(G)+3\nu_s+\sum_{i\in\exc}\ell_i$
by counting surviving segments. Also $Z=n_0-\nu_0+\sum_{i\in\exc}(a_i-j_i)$
and $|\mathcal B|=r+\sum_{i\in\exc}u_i$. Triangle insertions preserve
the number of high vertices and satisfy $\theta_i=g_i$. Substitution
in~\eqref{order}, followed by Lemma~\ref{remaining} and $\nu_s\le\eps(G)$, gives
\[
\begin{aligned}
 n&\le10r+3n_0-13\nu_0+3\eps(G)+16\nu_s+20\Theta+\sum_{i\in\exc}Q_i\\
  &\le10r+3n_0-13\nu_0+19\eps(G)+38\sum_{i=1}^s g_i.
\end{aligned}
\]
By Lemma~\ref{gain} and integrality, $3n_0\le38g_0$ unless $G_0=K_4$.

Suppose $G_0=K_4$. Then $g_1=0$ only if $G_1$ is the prism.
Indeed, $a_1>3$ implies $g_1>0$ by Lemma~\ref{gain}, and a side of
multiplicity $k\ge2$ gives $k$ removable edges for $k-1$ extra copies.
Every triangle insertion in the prism increases $F$ by
Lemma~\ref{local}(ii) and symmetry.
Thus, as $n\ge8$, the first step $i$ with $g_i>0$ expands a cubic
vertex incident with no removable edge. The second bound on $n$
has slack at least $18$ by Lemma~\ref{remaining} or, for a triangle
insertion, $38g_i-20g_i\ge18$. This covers $3n_0=12$. By~\eqref{totalgain},
\[
 n\le10r+19\eps(G)+38(r-\eps(G)/2)=48r.\qedhere
\]
\end{proof}

\clearpage
\begingroup
\normalsize
\setlength{\bibsep}{6pt plus 1pt}

\endgroup
\end{document}